\documentclass[11pt]{amsart}
\usepackage[hmargin=1.1in,vmargin=1.05in]{geometry}
\usepackage{amsmath,amssymb,amsthm}
\usepackage{lmodern}

\usepackage[colorlinks=true,linkcolor=blue,citecolor=blue,urlcolor=blue,
 pdftitle={A simple separable nuclear C*-algebra not isomorphic to its opposite},
 pdfauthor={Mehdi Moradi}]{hyperref}
\newtheorem{maintheorem}{Theorem}

\newtheorem{theorem}{Theorem}[section]
\newtheorem{proposition}[theorem]{Proposition}
\newtheorem{lemma}[theorem]{Lemma}
\newtheorem{corollary}[theorem]{Corollary}
\theoremstyle{remark}
\newtheorem{remark}[theorem]{Remark}
\newcommand{\C}{\mathbb C}
\newcommand{\Z}{\mathbb Z}
\newcommand{\Q}{\mathbb Q}
\newcommand{\T}{\mathbb T}
\newcommand{\CP}{\mathbb{CP}}
\newcommand{\op}{\mathrm{op}}
\newcommand{\one}{\mathbf{1}}
\newcommand{\cO}{\mathcal O}
\newcommand{\cK}{\mathcal K}
\newcommand{\cZ}{\mathcal Z}
\newcommand{\rank}{\operatorname{rank}}
\newcommand{\End}{\operatorname{End}}
\newcommand{\ch}{\operatorname{ch}}
\newcommand{\pr}{\operatorname{pr}}
\newcommand{\id}{\mathrm{id}}
\newcommand{\Kt}{\widetilde K^0}

\title[Simple nuclear \(C^*\)-algebras and their opposites]
{A simple separable nuclear \(C^*\)-algebra\\
not isomorphic to its opposite}
\author{Mehdi Moradi}
\address{Department of Mathematics, University of Toronto, Toronto,
Ontario, Canada M5S 2E4}
\email{mehdi.moradi@utoronto.ca}
\date{December 18, 2026}
\thanks{\emph{Use of AI.} I used OpenAI models to check the proofs and prepare the manuscript.}

\begin{document}
\begin{abstract}
We exhibit the first example of a simple separable unital AH algebra \(A\) with a unique
tracial state which is not stably isomorphic to its opposite.
Moreover, every \(*\)-antihomomorphism from \(A\) to itself is zero.
This answers a question of Phillips and Viola. We first choose the
line bundles in the point evaluations so that every endomorphism of
\(K_0(A)\) scaling the trace is an integral multiple of the identity.
We then use the order on \(K_0(C(\T^2,A))\) to distinguish the two
multiplications. The same algebra has continuum many pairwise
nonconjugate \(C^*\)-diagonals with isomorphic Weyl groupoids. 
\end{abstract}
\maketitle

\section*{Introduction}
The last three decades witnessed extensive development of Elliott's classification program for simple, separable, unital, nuclear \(C^*\)-algebras satisfying the Jiang--Su tensorial absorption and the universal coefficient theorem (UCT). One should note that the Elliott invariant is indifferent to taking the opposite algebra; therefore, finding a simple separable nuclear \(C^*\)-algebra without any anti-automorphism is challenging, as the only known obstructions applicable to nuclear algebras is Dixmier--Douady invariant of continuous trace algebras. 

Phillips \cite{P} constructed a simple separable \(C^*\)-algebra
which is not isomorphic to its opposite. Phillips and Viola
\cite{PV,PVUCT} obtained exact examples, including examples satisfying
UCT. Their obstruction comes from the
von Neumann algebra associated with a trace. They asked whether there
is a simple separable nuclear example
\cite[Question~8.3]{PV}, \cite[Question~7.5]{PVUCT}.
Dadarlat, Hirshberg and Phillips \cite{DHP} gave examples in the
equivariant setting.

In \cite[\S1.1 and \S2]{Moradi} we distinguished certain simple
exact algebras from their opposites by fixing a \(C^*\)-algebra
\(C\) and considering the ideal
\[
       J_C(A)=\ker\big(C\otimes_{\max}A\longrightarrow C\otimes A\big).
\]
An isomorphism of \(A\) with \(A^{\op}\) would give an isomorphism
of \(J_C(A)\) with \(J_C(A^{\op})\), with the same \(C\) on both
sides. Of course, if \(A\) is nuclear, both ideals vanish.

What happens if we take \(C=C(Y)\), with \(Y\) compact, and compare the ordered
\(K_0\)-groups of the tensor products themselves? At first sight
this gives no information either. Transposition of matrices gives
an order isomorphism
\[
          K_0(C(Y,A))\longrightarrow K_0(C(Y,A^{\op})).
\]
Suppose now that \(A\) is unital. How does this map compare with
the one coming from an isomorphism of \(A\) with \(A^{\op}\)?
The latter fixes scalar projections, whereas transposition
replaces a line bundle by its dual. We shall exploit this
difference for \(Y=\T^2\). Our first result answers the question
of Phillips and Viola.

\begin{maintheorem}\label{main}
There exists a simple separable unital AH algebra \(A\) with a unique
tracial state such that
\begin{enumerate}
\item[(i)] every complex-linear \(*\)-antihomomorphism \(A\to A\) is zero, and
\item[(ii)] \(A\otimes\cK\not\cong A^{\op}\otimes\cK\).
\end{enumerate}
In particular \(A\) is nuclear and \(A\not\cong A^{\op}\).
\end{maintheorem}

In the course of the proof we arrange that every automorphism of
\(A\) induces the identity on \(K_0(A)\). This has another
application. The result of Li and Raad \cite{LR} gives a natural
\(C^*\)-diagonal in our example. Our initial examples were non-separable and had a unique (up to unitary equivalence) Cartan subalgebra, so it was natural to find a similar example in the separable setting.

\begin{maintheorem}\label{many}
The algebra constructed in Theorem~\ref{main} has continuum many
\(C^*\)-diagonals, including the natural one, with isomorphic
Weyl groupoids. No automorphism of \(A\) carries one member of this
family onto another. For distinct members \(D,D'\), no automorphism
of \(A\otimes\cK\) carries \(D\otimes c_0\) onto \(D'\otimes c_0\).
\end{maintheorem}

We describe the idea of the proof of Theorem~\ref{main}. Let
\(x_1,x_2,x_3\) be the usual generators of \(H^1(\T^3,\Z)\) and let
\(a,b\) be those of \(H^1(\T^2,\Z)\). The line bundle on
\(\T^2\times\T^3\) with first Chern class \(a x_i+b x_j\) has
Chern character
\[
    1+a x_i+b x_j-abx_ix_j.
\]
We keep \(\T^3\) as a factor of the spectrum of each building block.
The other torus parametrizes projections. We arrange that a nonzero
antihomomorphism would induce the identity on \(K_0(A)\). Since
the last term is an exterior product, transposition in the
parameter space changes its sign. The two middle terms come from the
same construction on a circle. We shall see that the vanishing of
the second Chern class would give three classes \(g_i\) in
\(H^1(\T^3,\Q)\) such that
\[
       g_i g_j=-x_i x_j\qquad(1\leq i<j\leq3).
\]
This is impossible since the determinant of the exterior square
of a \(3\times3\) matrix is a square.

There are two things to take care of. First, the antihomomorphism
need not respect the building blocks. We use different primes on
the projective factors to recover certain quotients of the kernel
of the trace on \(K_0\). The choice of the bundles in the point
evaluations then determines the induced maps on these quotients.
Secondly, the rank of a projection doubles at each stage. Following
Villadsen \cite{V}, we tensor the point evaluations with line bundles
on projective spaces. This allows us to pass from the vanishing of
a Chern class one above the rank at an arbitrarily late stage to the
vanishing of the second Chern class at the stage where we started.

In Section~\ref{comparison} we compute the order on
\(K_0(C(\T^2,B))\) for the stably finite examples \(B\) of
\cite[Theorem~C and Corollary~D]{Moradi}.
We also explain why tensoring with \(\cO_\infty\) has different
consequences in the two constructions.

For Theorem~\ref{many} we use two copies of the same point
evaluation. A trivial bundle of rank two over \(\T^2\) can be
written as the direct sum of a line bundle and its dual. Applying
this observation to the multiplicity space gives a different
decomposition into lines. How can one tell the resulting diagonals
apart? In each case the map \(K_0(D)\to K_0(A)\) is onto. In
Section~\ref{cartan} we compute instead the subgroup of \(K_0(A)\)
generated by the classes of projections belonging to \(D\) itself.

\section{Preliminaries}\label{prelim}

\subsection{Notation and opposite algebras}
All homomorphisms and antihomomorphisms of \(C^*\)-algebras are
complex-linear and preserve the involution. We do not assume that
they preserve the unit. Write \(\cK=\cK(\ell^2(\mathbb N))\) and
identify \(c_0\) with its usual diagonal. We use the spatial tensor
product unless the maximal norm is indicated. We write
\[
        B\cong_{\rm st} D
        \quad\Longleftrightarrow\quad B\otimes\cK\cong D\otimes\cK.
\]
The opposite algebra \(B^{\op}\) has the same underlying complex
Banach space as \(B\), with
\[
     a^{\op}b^{\op}=(ba)^{\op},\qquad
     (a^{\op})^*=(a^*)^{\op}.
\]
We use the identifications
\[
  M_n(B)^{\op}\cong M_n(B^{\op}),\qquad
  (B\otimes\cK)^{\op}\cong B^{\op}\otimes\cK,
\]
given by transposition in the matrix factor. In particular
\(B\cong_{\rm st}B^{\op}\) if and only if \(B\otimes\cK\) admits
a \(*\)-antiautomorphism.

\subsubsection{Families of projections}\label{familyprelim}
Let \(B,D\) be unital and let \(\theta:B\to M_N(D)\) be an
antihomomorphism. For a compact Hausdorff space \(Y\), a projection
\(p\in M_n(C(Y,B))\) gives a projection over \(C(Y,D)\) by
\[
       y\longmapsto\big(\theta(p_{ji}(y))\big)_{i,j=1}^n
                         \in M_n(M_N(D)).
\]
Here we transpose the \(n\) by \(n\) matrix of blocks. Applied to
a partial isometry this operation interchanges the initial and
final projections. Hence it preserves Murray--von Neumann
equivalence and gives a positive homomorphism
\[
        T_Y:K_0(C(Y,B))\longrightarrow K_0(C(Y,D)).
\]
For a one-point space we write \(F=T_{\mathrm{pt}}\). These maps
commute with pullbacks in \(Y\). For the exterior product we have
\begin{equation}\label{transpose}
 T_Y(d\boxtimes w)=d^\vee\boxtimes F(w)
       \qquad(d\in K^0(Y),\ w\in K_0(B)).
\end{equation}
Indeed, for projections \(q\) over \(C(Y)\) and \(p\) over \(B\)
the image of \(q\otimes p\) is, up to a permutation of matrix
indices, \(q^{\rm t}\otimes(\theta(p_{ji}))_{i,j}\). Since
\(q^{\rm t}=\overline q\), its range is the conjugate of the
range bundle of \(q\), which the Hermitian metric identifies with
the dual. This proves \eqref{transpose} by additivity. For a
homomorphism the same formula holds with \(d\) in place of
\(d^\vee\).

\subsubsection{Traces and full corners}
For a tracial state \(\tau\) on \(B\) we use the pairing
\[
     \tau_*([p])=(\operatorname{Tr}_n\otimes\tau)(p),
                \qquad p=p^*=p^2\in M_n(B),
\]
where \(\operatorname{Tr}_n\) is the unnormalized trace. The
identifications \(K_0(B)=K_0(M_n(B))=K_0(B\otimes\cK)\) are
given by the upper left corners.

\begin{lemma}\label{compression}
Let \(B\) be a simple unital \(C^*\)-algebra with a unique
tracial state \(\tau\). Suppose that \(\Phi\) is an automorphism
or an antiautomorphism of \(B\otimes\cK\). For some \(N\) there
is a homomorphism or an antihomomorphism \(\theta:B\to M_N(B)\),
respectively, which induces the same automorphism \(F\) of
\(K_0(B)\) as \(\Phi\). Moreover,
\[
             \tau_* F=c\tau_*,\qquad
             c=(\operatorname{Tr}_N\otimes\tau)(\theta(1))>0.
\]
\end{lemma}
\begin{proof}
Put \(e=1_B\otimes e_{11}\). Approximating \(\Phi(e)\) by a
self-adjoint element of \(M_N(B)\) and cutting at \(1/2\), we
obtain a projection \(p\in M_N(B)\) with
\(\|p-\Phi(e)\|<1\). Take \(v\) with \(v^*v=\Phi(e)\) and
\(vv^*=p\). Then
\[
                  \theta(x)=v\Phi(x\otimes e_{11})v^*
\]
has the required property, since conjugation by \(v\) on the
corner preserves projection classes at every matrix level.
The trace \((\operatorname{Tr}_N\otimes\tau)\circ\theta\) takes
the value \(c\) at the unit. By faithfulness \(c>0\), and by
uniqueness this trace is \(c\tau\). Taking matrix traces gives
the assertion in either case.
\end{proof}

\subsection{Homogeneous algebras and vector bundles}\label{homogeneous}
Let \(X\) be a connected finite CW complex and \(E\) a Hermitian
vector bundle of rank \(r>0\) over \(X\). Write
\[
               B=\Gamma(X,\End E).
\]
Choosing \(E\) as a summand of a trivial bundle realizes \(B\)
as a full corner of a matrix algebra over \(C(X)\). These are
the homogeneous building blocks of the approximately homogeneous
(AH) algebra in Theorem~\ref{main}.

For a finite CW complex \(Y\) we use the Morita equivalence
\begin{equation}\label{range}
   K_0(C(Y,B))\cong K^0(Y\times X),\qquad
   [p]\longmapsto [\operatorname{ran}p].
\end{equation}
Here a matrix projection acts on a direct sum of copies of the
pullback of \(E\). In particular \([1_B]\) corresponds to \([E]\).
We denote both the trivial line and its class by \(\one\).
For a tracial state \(\tau\) on \(B\), connectedness of \(X\) gives
\[
       \tau_*(w)=\frac{\rank(w)}r,\qquad
       \ker\tau_*=\Kt(X).
\]
Indeed, traces are obtained by integrating the normalized fibre
traces against probability measures on \(X\).

The positive cone in \eqref{range} consists precisely of classes
of vector bundles. Indeed, the range of a projection is a vector
bundle. Conversely, \(E^\vee\) embeds into a trivial bundle,
and \(E\otimes E^\vee\) contains the trivial
line spanned by the identity. Thus some direct sum of copies of
\(E\) contains a trivial line. Pulling back to \(Y\times X\)
and taking direct sums proves the assertion, since every vector
bundle over \(Y\times X\) embeds into a trivial bundle.

We will use the following consequence of continuity of ordered
\(K_0\) \cite{Blackadar}. Suppose \(B=\varinjlim(B_j,\phi_j)\),
where the \(B_j\) are homogeneous as above. If a class at stage
\(n\) has positive image in \(K_0(C(Y,B))\), its image at some
stage \(m\geq n\) is the class of a vector bundle. Indeed a
projection representing the limit class is equivalent to one
coming from a stage, by approximation and functional calculus.
Equality of the two classes holds at a common later stage.

\subsubsection{Chern classes}
We write products for cup products and suppress pullbacks by
coordinate projections. Recall that the first Chern class
identifies the group of line bundles under tensor product with
\(H^2(X,\Z)\). For a virtual bundle \(w=[V]-[W]\) put
\[
       c(w)=c(V)c(W)^{-1},\qquad
       \ch(w)=\ch(V)-\ch(W).
\]
For a finite CW complex the Chern character gives an isomorphism
\cite{Atiyah}
\[
     \ch:K^0(X)\otimes\Q\longrightarrow
               \bigoplus_{i\geq0}H^{2i}(X,\Q).
\]
In particular, if \(K^0(X)\) is torsion-free, two classes having
the same Chern character are equal. Write \(\ch_i\) for the
component of degree \(2i\).
Thus for a line bundle \(L\) we have \(\ch(L)=\exp(c_1(L))\), and
in general
\begin{equation}\label{chern}
       \ch_1(w)=c_1(w),\qquad
       \ch_2(w)=\tfrac12 c_1(w)^2-c_2(w).
\end{equation}
For example, if \(w\) is positive of rank one, then
\(\ch_2(w)=\tfrac12 c_1(w)^2\). What if \(w\) only becomes
positive in an inductive limit? Its rank may by then be much
larger than one. This is the point of Lemma~\ref{descent}.

\subsubsection{Tori and projective spaces}\label{tori}
Let \(t\) generate \(H^1(\T,\Z)\) and let \(a,b\) be its
pullbacks by the two coordinate projections of \(\T^2\). For
the line bundle \(L\) with \(c_1(L)=ab\) put \(\beta=[L]-\one\).
By the circle computation and the K\"unneth formula
\cite{Atiyah,Blackadar},
\[
       \Kt(\T)=0,\qquad
       K^0(\T^2)=\Z\one\oplus\Z\beta,\qquad
       \beta^\vee=-\beta.
\]
Indeed, \(\Kt(\T^2)\cong\Z\), and \(c_1(\beta)=ab\) generates
\(H^2(\T^2,\Z)\). Dualizing negates this generator.
Write \(x_i\) for the pullback of \(t\) by the \(i\)-th coordinate
of \(\T^3\). For \(1\leq i<j\leq3\) let \(B_{ij}\) be the pullback
of \(L\) by the \(i\)-th and \(j\)-th coordinates, in this order.
Then
\[
    b_{ij}=[B_{ij}]-\one,\qquad c_1(B_{ij})=x_ix_j,\qquad
    K^0(\T^3)=\Z\one\oplus\bigoplus_{i<j}\Z b_{ij}.
\]
The three reduced summands are obtained by pulling back
\(\Kt(\T^2)\) from the three coordinate two-tori.

Write \(H\) for the hyperplane line bundle on \(\CP^d\) and
put \(h=[H]-\one\), \(s=c_1(H)\). The projective bundle formula
and the cohomology of projective space give
\[
 \begin{aligned}
     K^0(X\times\CP^d)&=K^0(X)[h]/(h^{d+1}),\\
     H^*(X\times\CP^d,\Q)&=H^*(X,\Q)[s]/(s^{d+1}).
 \end{aligned}
\]
For a positive integer \(q\) the map raising the homogeneous
coordinates to the \(q\)-th power pulls \(H\) back to
\(H^{\otimes q}\). Thus the two
substitutions we shall use are
\[
             h\longmapsto(1+h)^q-1,\qquad s\longmapsto qs.
\]

\subsection{Cartan subalgebras}
Let \(D\) be a unital abelian subalgebra of a unital \(C^*\)-algebra
\(B\). Write
\[
          N_B(D)=\{a\in B:aDa^*\subseteq D,\ a^*Da\subseteq D\}.
\]
Recall that \(D\) is a Cartan subalgebra if it is maximal abelian,
there is a faithful conditional expectation of \(B\) onto \(D\)
and \(N_B(D)\) generates \(B\). It is a \(C^*\)-diagonal if,
in addition, each character of \(D\) admits a unique state
extension to \(B\).

Put \(Y=\widehat D\). An element \(a\in N_B(D)\) defines a
partial homeomorphism \(\alpha_a\) of \(Y\) by
\begin{equation}\label{normalizer}
    (a^*da)(y)=(a^*a)(y)d(\alpha_a(y))
                  \qquad(d\in D,\ (a^*a)(y)>0).
\end{equation}
For a Cartan subalgebra of a separable \(B\), the groupoid of
germs of these maps is the Weyl groupoid \(\mathcal G\) of
\((B,D)\). It is Hausdorff and \'etale. By Renault's
reconstruction theorem \cite[Theorem~5.9 and Proposition~5.11]{Renault},
the Weyl twist, with associated complex line bundle \(\mathcal L\),
gives
\[
       (B,D)\cong\big(C^*_r(\mathcal G,\mathcal L),C(Y)\big).
\]
For a \(C^*\)-diagonal the groupoid is principal. An open set
\(U\subseteq\mathcal G\) is a bisection if the source and range
maps \(s,r\) are both one-to-one on \(U\).

\begin{lemma}\label{unitsection}
Let \(U\) be a compact open bisection of \(\mathcal G\).
If \(\mathcal L|_U\) is trivial, then
\[
           \one_{s(U)}\sim\one_{r(U)}\quad\text{in }B.
\]
\end{lemma}
\begin{proof}
Take a section \(v\) of norm one at every point of \(U\) and
extend it by zero. Since the source and range maps are one-to-one
on \(U\), convolution gives \(v^*v=\one_{s(U)}\) and
\(vv^*=\one_{r(U)}\).
\end{proof}

\section{The inductive system}\label{system}

\subsection{The building blocks}
Let \(q_1,q_2,\ldots\) be the odd primes in increasing order. Put
\[
   d_j=2^{j-1},\qquad X_0=\T^3,\qquad
   X_j=X_{j-1}\times\CP^{d_j}\quad(j\geq1).
\]
Write \(\rho_j:X_j\to X_{j-1}\) for the projection, and \(H_j\) for
the hyperplane line bundle on the last factor, pulled back to \(X_j\).
We use the same notation for its pullbacks by coordinate projections.
Let \(\delta_n:X_n\to X_n\) be the identity on \(\T^3\) and the map
\[
   [z_0:\cdots:z_{d_i}]\longmapsto
        [z_0^{q_i}:\cdots:z_{d_i}^{q_i}]
\]
on the \(i\)-th projective factor, \(1\leq i\leq n\). Thus
\(\delta_n\) is onto and \(\delta_n^*H_i\cong H_i^{\otimes q_i}\).
Put \(f_j=\delta_{j-1}\circ\rho_j\). For \(k<l\) write
\(f_{k,l}=f_{k+1}\circ\cdots\circ f_l\) and set \(f_{k,k}=\id_{X_k}\).

Choose \(z_j\in X_{j-1}\) so that for every \(k\),
\begin{equation}\label{points}
  \{f_{k,j-1}(z_j):j>k\}\text{ is dense in }X_k.
\end{equation}
Indeed, enumerate the pairs consisting of \(k\) and a nonempty member
of a countable base for \(X_k\). For each pair take a new \(j>k\)
and use surjectivity. Choose the remaining points arbitrarily.

For the time being let \(M_j\) be any line bundle on \(X_{j-1}\).
We specify \(M_j\) in Section~\ref{rigidity}. Starting with the
trivial line \(E_0\) on \(X_0\), put
\begin{equation}\label{bundles}
  L_j=H_j\otimes\rho_j^* M_j,\qquad
  E_j=f_j^*E_{j-1}\oplus(L_j\otimes E_{j-1}|_{z_j}).
\end{equation}
Here the fibre at \(z_j\) is regarded as a constant vector space.
Notice that \(E_j\) has rank \(2^j\) and has a trivial line as a
direct summand. Let \(A_j=\Gamma(X_j,\End E_j)\) and define
\[
  \phi_j:A_{j-1}\longrightarrow A_j,\qquad
  \phi_j(c)(x)=c(f_j(x))\oplus
     \big(1_{L_j(x)}\otimes c(z_j)\big).
\]
These are injective unital \(*\)-homomorphisms. Let
\(A=\varinjlim(A_j,\phi_j)\).

\begin{lemma}\label{simple}
For any choice of the \(M_j\), the algebra \(A\) is simple, separable,
unital and nuclear, and has a unique tracial state \(\tau\).
\end{lemma}
\begin{proof}
Each \(A_j\) is a full corner of a matrix algebra over \(C(X_j)\).
It remains to check simplicity and the assertion about traces. Let
\(0\ne c\in(A_k)_+\). By \eqref{points} there is \(j>k\) such that
\(c(f_{k,j-1}(z_j))\ne0\). This value occurs in the point evaluation
summand at every point of \(X_j\). Hence the image of \(c\) is full
in \(A_j\). A quotient by a proper ideal of \(A\) is therefore
isometric on each \(A_k\), and hence on \(A\).

Identify tracial states on \(A_j\) with probability measures on
\(X_j\) as in Section~\ref{homogeneous}. The two summands have
the same rank, so restriction along \(\phi_j\) sends \(\mu\) to
\(\frac12(f_j)_*\mu+\frac12\delta_{z_j}\), where
\(\delta_{z_j}\) denotes the point mass. This contracts the total
variation distance to at most half its original value. The trace spaces
are nonempty and compact, so their inverse limit is nonempty.
Iteration of the estimate gives uniqueness.
\end{proof}

\subsection{The connecting maps on \texorpdfstring{\(K_0\)}{K0}}
Let \(Y\) be a finite CW complex. Under \eqref{range} the map
from \(K^0(Y\times X_{j-1})\) to \(K^0(Y\times X_j)\) induced
by \(\phi_j\), with \(Y\) left fixed, is
\begin{equation}\label{connecting}
 v\longmapsto(\id_Y\times f_j)^*v+
     [L_j]\pr_Y^*\big(v|_{Y\times\{z_j\}}\big).
\end{equation}
Indeed, on the second summand we first restrict the range bundle
to \(Y\times\{z_j\}\) and then tensor with \(L_j\). In particular
for \(Y\) a point the connecting map is
\begin{equation}\label{kzero}
 v\longmapsto f_j^*v+\rank(v)[L_j].
\end{equation}

Write \(R_n=\Kt(X_n)\) and \(G=\ker\tau_*\subset K_0(A)\).
Since \(\tau_*(v)=2^{-n}\rank(v)\) at stage \(n\), we have
\begin{equation}\label{G}
 G=\varinjlim(R_n,f_{n+1}^*),\qquad
 \tau_*(K_0(A))=\Z[1/2].
\end{equation}
In particular the group \(G\), with the indicated maps from the
\(R_n\), is independent of the \(M_j\).

\begin{lemma}\label{basis}
The group \(R_n\) is free of finite rank and is generated by
\([B]-\one\) as \(B\) runs through the line bundles on \(X_n\).
The endomorphism \(D_n=\delta_n^*|_{R_n}\) is invertible over
\(\Z[1/q_1,\ldots,1/q_n]\) and modulo \(2\).
\end{lemma}
\begin{proof}
Write \(t_i=[H_i]-\one\). By Section~\ref{tori},
\[
 K^0(X_n)=K^0(\T^3)\otimes
      \bigotimes_{i=1}^n\Z[t_i]/(t_i^{d_i+1}).
\]
Use the basis \(\one,b_{12},b_{13},b_{23}\) in the first
factor. Expanding any nonconstant basis monomial
as a product of differences of lines gives a sum of line classes
with integer coefficients adding up to zero. This proves the
generation assertion.

The substitution \(t_i\mapsto(1+t_i)^{q_i}-1\) fixes the coefficient
ring \(K^0(\T^3)\) and is triangular in the monomial basis, ordered
by degree. Its diagonal entries are products of powers of the
\(q_i\). This proves both assertions about \(D_n\).
\end{proof}

All maps in \eqref{G} are injective. Taking ranks in \eqref{kzero}
shows that the maps on the full groups are injective as well.
In particular \(K_0(A)\) is torsion-free.

\section{Rigidity of \texorpdfstring{\(K_0\)}{K0}}\label{rigidity}

\subsection{Divisibility in the kernel of the trace}
The following observation explains the use of different primes.
Although an endomorphism of \(G\) need not leave the copy of \(R_n\)
in \(G\) invariant, we can still associate to it a rational matrix
of size \(\rank R_n\).

For \(m\geq n\) let \(r_{n,m}:R_m\to R_n\) be restriction at points
of the last \(m-n\) factors. In the notation of Lemma~\ref{basis}
this amounts to setting \(t_i=0\) for \(i>n\). If \(w\in G\) is
represented by \(w_m\in R_m\), \(m\geq n\), put
\begin{equation}\label{pi}
       \pi_n(w)=D_n^{-(m-n)}r_{n,m}(w_m)\in R_n\otimes\Q .
\end{equation}
This is well defined since
\(r_{n,m+1}f_{m+1}^*=D_n r_{n,m}\). We have
\begin{equation}\label{bounds}
 R_n\subseteq\pi_n(G)\subseteq R_n\otimes\Z[1/q_1,\ldots,1/q_n].
\end{equation}
Moreover, the \(\pi_n\) separate points, since \(\pi_n\) is the
identity on \(R_n\).

\begin{lemma}\label{divisible}
For a prime \(q\) write \(G(q)=\bigcap_{a\geq1}q^aG\). Then
\[
             \ker\pi_n=\sum_{i>n}G(q_i).
\]
Consequently, for every group endomorphism \(F:G\to G\) there is
a unique linear map \(F_n:R_n\otimes\Q\to R_n\otimes\Q\) satisfying
\(\pi_n F=F_n\pi_n\).
\end{lemma}
\begin{proof}
If \(i>n\), no nonzero element of the group on the right of
\eqref{bounds} is divisible by every power of \(q_i\). Thus
\(\pi_n(G(q_i))=0\).

Conversely, suppose that \(\pi_n(w)=0\). Take \(w_m\) as in
\eqref{pi}. Since \(r_{n,m}(w_m)=0\), each monomial occurring in
\(w_m\) has a factor \(t_i\) for some \(i>n\). Under \(b\) further
connecting maps this factor becomes
\[
  (1+t_i)^{q_i^b}-1=\sum_{k=1}^{d_i}\binom{q_i^b}{k}t_i^k .
\]
Fix \(a\geq1\). From
\(k\binom{q_i^b}{k}=q_i^b\binom{q_i^b-1}{k-1}\) it follows that
all the coefficients are divisible by \(q_i^a\) as soon as
\(b\geq a+\lfloor\log_{q_i}d_i\rfloor\). Dividing the image of the
monomial by \(q_i^a\) still gives an integral class of rank zero.
Thus this monomial represents an element of \(G(q_i)\). The prime
may depend on the monomial.

Each \(G(q_i)\) is preserved by every endomorphism of \(G\).
It follows that \(F\) induces an endomorphism of \(\pi_n(G)\).
Tensoring with \(\Q\) and using \eqref{bounds} gives the assertion.
\end{proof}

\subsection{The choice of the line bundles}
Write \(u=[1_A]\). Denote by \(e_m\) the image of \(\one\) at
stage \(m\) in \(K_0(A)\), and by \(\ell_j\) the image of
\([L_j]-\one\) at stage \(j\) in \(G\). We have \(e_0=u\) and
\(e_{j-1}=2e_j+\ell_j\) by \eqref{kzero}. Hence
\begin{equation}\label{hm}
      h_m:=u-2^m e_m=\sum_{j=1}^m 2^{j-1}\ell_j\in G .
\end{equation}
We use congruences in \(\Z_{(2)}\), the ring of rationals with odd
denominator. By \eqref{bounds} all coordinates of \(\pi_n(w)\)
belong to this ring for \(w\in G\).

\begin{lemma}\label{choice}
We can choose the line bundles \(M_j\) so that for every \(n\geq0\),
every surjective homomorphism \(\lambda:R_n\to\Z\) and every
\(t\in\Z_{(2)}\) there is a \(j>n\) such that
\begin{equation}\label{congruence}
      \lambda\pi_n(h_m)\not\equiv t\pmod {2^j}
                   \qquad(m\geq j).
\end{equation}
Here and below we use the same letter for a homomorphism and its
rational linear extension.
\end{lemma}
\begin{proof}
Enumerate the countably many triples \((n,\lambda,t)\), and assign them
successively to strictly increasing integers \(j>n\). At the
unassigned indices take \(M_j\) trivial. Suppose \((n,\lambda,t)\)
is assigned to \(j\) and all preceding bundles have been chosen.
Take for \(M_j\) the pullback of a line \(B\) on \(X_n\) by the
ordinary projection \(X_{j-1}\to X_n\). Then
\[
     \pi_n(\ell_j)=D_n^{-(j-n)}([B]-\one).
\]
Indeed, restriction makes the factor \(H_j\) trivial. Since \(D_n\)
is invertible modulo \(2\), the functional
\(\lambda D_n^{-(j-n)}\) is nonzero modulo \(2\). By
Lemma~\ref{basis} some \(B\) gives an odd value, while the trivial
line gives zero. By \eqref{hm} the resulting two values of
\(\lambda\pi_n(h_j)\) differ by \(2^{j-1}\) modulo \(2^j\).
Choose one which is not congruent to \(t\) modulo \(2^j\).

All later terms of \eqref{hm} vanish modulo \(2^j\) after applying
\(\lambda\pi_n\). Moreover, changing a subsequent bundle does not
alter the maps on \(G\) in \eqref{G}. Thus all the choices made
earlier remain valid.
\end{proof}

\subsection{Endomorphisms scaling the trace}
Fix the line bundles of Lemma~\ref{choice} for the rest of the paper.

\begin{proposition}\label{rigid}
Let \(F:K_0(A)\to K_0(A)\) be a group endomorphism such that
\(\tau_*F=c\tau_*\) for some real number \(c\).
Then \(c\in\Z\) and \(F=c\,\id\).
\end{proposition}
\begin{proof}
Since \(c=\tau_*F(u)\in\Z[1/2]\), write \(c=a/2^b\) with
\(a\in\Z\) and \(b\geq0\). Put
\[
            P=2^bF-a\,\id:K_0(A)\longrightarrow G .
\]
Apply Lemma~\ref{divisible} to \(P|_G\), and denote the resulting
linear maps by \(P_n\). Applying \(\pi_n P\) to \eqref{hm} gives
\begin{equation}\label{row}
 P_n\pi_n(h_m)=\pi_nP(u)-2^m\pi_nP(e_m).
\end{equation}
Suppose \(P_n\ne0\). Choose a rational row \(\mu\) so that
\(\lambda=\mu P_n\) has relatively prime integral entries. This
can be done by rescaling a single nonzero row of \(P_n\). Write
\(t=\mu\pi_nP(u)\) and choose \(l\geq0\) so that \(2^l\mu\)
has entries in \(\Z_{(2)}\). For \(m\geq l\) we have
\[
     \lambda\pi_n(h_m)-t
       =-2^m\mu\pi_nP(e_m)\in 2^{m-l}\Z_{(2)}.
\]
In particular \(t\in\Z_{(2)}\). Take \(j\) from Lemma~\ref{choice}
for \((n,\lambda,t)\) and let \(m\geq j+l\). This contradicts
\eqref{congruence}. Hence \(P_n=0\) for all \(n\).

Since the \(\pi_n\) separate points, \(P|_G=0\). Also
\(\pi_nP(u)\in 2^m(R_n\otimes\Z_{(2)})\) for every \(m\) by
\eqref{row}. Thus \(P(u)=0\). For every \(w\in K_0(A)\) we have
\(2^m w-ku\in G\) for some \(m\geq0\) and \(k\in\Z\), so
\(2^m P(w)=0\). It follows that \(2^b F=a\,\id\).
Finally \(F|_G\) induces an integral matrix on
\(\pi_0(G)=R_0=\Z^3\). This matrix is \(cI\), proving \(c\in\Z\)
and hence \(F=c\,\id\).
\end{proof}

\begin{remark}
If we only wanted to deal with unit preserving maps we could take
\(t=0\) in Lemma~\ref{choice}, since \(P(u)=0\) would be automatic.
Allowing all \(t\) will let us work with an arbitrary full corner
of the stabilization.
\end{remark}

\begin{corollary}\label{unital}
Every nonzero \(*\)-homomorphism or \(*\)-antihomomorphism
\(\theta:A\to A\) is unital and induces the identity on \(K_0(A)\).
\end{corollary}
\begin{proof}
Let \(F\) be the induced map on \(K_0(A)\), using transposition
as in Section~\ref{familyprelim} in the antihomomorphism case.
Set \(c=\tau(\theta(1))\).
By simplicity \(\tau\) is faithful, so \(0<c\leq1\).
Since \(c^{-1}\tau\circ\theta\) is a tracial state, it equals \(\tau\).
Taking matrix traces gives \(\tau_*F=c\tau_*\). By
Proposition~\ref{rigid}, \(c=1\) and \(F=\id\). Faithfulness now
gives \(\theta(1)=1\).
\end{proof}

\section{Families of projections}\label{families}

\subsection{Positivity and the second Chern class}
We first show that, under a restriction on the fibres, positivity
in the limit forces the same vanishing of \(c_2\) as positivity
at the original stage. We use rational cohomology throughout this
section.

\begin{lemma}\label{descent}
Let \(Y\) be a finite CW complex and let \(v\in K^0(Y\times X_n)\)
be such that
\[
                 v|_{Y\times\{x\}}=\one\quad(x\in X_n).
\]
If the image of \(v\) in \(K_0(C(Y,A))\) is positive, then
\(c_2(v)=0\).
\end{lemma}
\begin{proof}
Denote by \(v_k\) the image of \(v\) at stage \(k\geq n\). By
\eqref{connecting} we have, inductively,
\[
        v_k|_{Y\times\{x\}}=2^{k-n}\one\qquad(x\in X_k).
\]
In particular \(\rank(v_k)=2^{k-n}\).
For \(k>n\) put \(r=2^{k-1-n}\), \(s_k=c_1(H_k)\) and
\(b_k'=\rho_k^*c_1(M_k)\). By the Whitney sum formula,
\begin{equation}\label{whitney}
 c(v_k)=(\id_Y\times f_k)^*c(v_{k-1})(1+s_k+b_k')^r .
\end{equation}
As a module over \(H^*(Y\times X_{k-1},\Q)\), the cohomology
of \(Y\times X_k\) is free on \(1,s_k,\ldots,s_k^{d_k}\).
Notice that \(r\leq d_k\). The coefficient of \(s_k^r\) in
\(c_{2r+1}(v_k)\) is
\begin{equation}\label{coefficient}
       (\id_Y\times\delta_{k-1})^*c_{r+1}(v_{k-1}).
\end{equation}
Indeed, we must choose \(s_k\) in each of the \(r\) factors on the
right of \eqref{whitney}. This explains why the choice of \(M_k\)
in Lemma~\ref{choice} does not interfere with the computation.
The pullback in \eqref{coefficient} is injective. It is the identity
on the cohomology of \(Y\times\T^3\) and sends \(s_i\) to \(q_i s_i\)
for \(i<k\).

By continuity of ordered \(K_0\), some \(v_m\) is represented by
a vector bundle. Hence
\(c_{2^{m-n}+1}(v_m)=0\). By \eqref{coefficient}, vanishing of
the Chern class one above the rank passes to the preceding stage.
Repeating this down to \(n\) gives \(c_2(v)=0\).
\end{proof}

\subsection{The change of sign}
We apply Lemma~\ref{descent} with \(Y=\T^2\). The two coordinate
circles will allow us to use the same three classes for all three
pairs \(i<j\).

\begin{proof}[Proof of Theorem~\ref{main}]
Suppose that either assertion fails. We first obtain an
antihomomorphism \(\theta:A\to M_N(A)\) inducing the identity
on \(K_0(A)\). If (i) fails, this follows from
Corollary~\ref{unital} with \(N=1\).

If (ii) fails, \(A\otimes\cK\) admits a \(*\)-antiautomorphism.
By Lemma~\ref{compression} we obtain an antihomomorphism
\(\theta:A\to M_N(A)\) for which the induced map \(F\) is an
automorphism of \(K_0(A)\) satisfying \(\tau_*F=c\tau_*\), \(c>0\).
Applying Proposition~\ref{rigid} to \(F\) and \(F^{-1}\) shows
that \(c\) and \(c^{-1}\) are integers. Hence \(c=1\) and \(F=\id\).
We do not need cancellation of projections.

In either case we have \(T_{\mathrm{pt}}=\id\) in
\eqref{transpose}. Use the notation of Section~\ref{tori}.
For \(1\leq i\leq3\) let \(U_i\)
be the class of the line with first Chern class \(t x_i\) on
\(\T\times\T^3\), less the trivial line. Its restriction to
\(\T\times\{x\}\) is zero. Hence \eqref{connecting} carries \(U_i\)
to its ordinary coordinate pullback at every subsequent stage.
We use the same notation for these classes and their images in
\(K_0(C(\T,A))\). Similarly, the classes \(b_{ij}\) are
preserved by \eqref{kzero}.

Choose \(n\) large enough that all three \(T_{\T}(U_i)\) are
represented by classes \(W_i\in K^0(\T\times X_n)\). We may assume
that
\begin{equation}\label{restrictions}
    W_i|_{\{1\}\times X_n}=0,\qquad
    W_i|_{\T\times\{x\}}=0\quad(x\in X_n).
\end{equation}
For the first equality evaluate at \(1\) and use naturality and
injectivity of the maps on \(K_0(A_n)\) into \(K_0(A)\).
The second follows from rank zero and \(\Kt(\T)=0\).

Now take \(Y=\T^2\) and let \(p_1,p_2:Y\to\T\) be the coordinate
projections, so \(a=p_1^*t\) and \(b=p_2^*t\).
We write \(p_l^*\) also for pullback by \(p_l\times\id_{X_n}\).

For \(i<j\) consider the line on \(Y\times X_n\) with first Chern
class \(a x_i+b x_j\). Its class is
\begin{equation}\label{line}
      \one+p_1^*U_i+p_2^*U_j-\beta\boxtimes b_{ij}.
\end{equation}
To see this, apply the Chern character. We have
\(\ch(U_i)=t x_i\), \(\ch(\beta)=ab\) and
\(\ch(b_{ij})=x_ix_j\). Moreover,
\[
   \exp(a x_i+b x_j)=1+a x_i+b x_j-abx_ix_j
\]
since \(x_i a=-a x_i\) and \(x_i b=-b x_i\).
The group \(K^0(Y\times X_n)\) is torsion-free by the K\"unneth
formula, so the equality holds integrally.

Apply \(T_Y\) to the image of \eqref{line} in \(K_0(C(Y,A))\).
By naturality and \eqref{transpose} the resulting class is
represented at stage \(n\) by
\begin{equation}\label{virtual}
    v_{ij}=\one+p_1^*W_i+p_2^*W_j+\beta\boxtimes b_{ij}.
\end{equation}
Notice that we chose the line in \eqref{line} \emph{after} fixing
\(n\). Its constant term in the limit is \(e_n\), which is fixed
by \(T_{\mathrm{pt}}\). No map from \(A_n\) into \(M_N(A_n)\)
is being assumed.

The image of \(v_{ij}\) is positive. Also, by \eqref{restrictions}
and \(\rank(b_{ij})=0\), its restriction over every point of
\(X_n\) is \(\one\) in \(K^0(Y)\). Lemma~\ref{descent} gives
\(c_2(v_{ij})=0\).

Restrict all the projective factors to points. By
\eqref{restrictions} we can write
\[
    \ch(W_i|_{\T\times\T^3})=t(g_i+h_i'),\qquad
    g_i\in H^1(\T^3,\Q),\quad h_i'\in H^3(\T^3,\Q).
\]
After this restriction, \eqref{virtual} gives
\[
   c_1(v_{ij})=a g_i+b g_j,\qquad
   \ch_2(v_{ij})=a h_i'+b h_j'+abx_ix_j.
\]
Comparing the coefficients of \(ab\) in \eqref{chern}, we get
\[
      x_i x_j=-g_i g_j,\qquad 1\leq i<j\leq3 .
\]
Hence \(g(x_i)=g_i\) defines a linear map on \(H^1(\T^3,\Q)\)
with \(\bigwedge^2g=-I\). This is impossible, since
\[
            (\det g)^2=\det(\textstyle\bigwedge^2g)=-1 .\qedhere
\]
\end{proof}

\section{Comparison with the exact examples}\label{comparison}

\subsection{The comparison ideal}
For a fixed exact \(C^*\)-algebra \(C\) put
\[
 J_C(B)=\ker\big(C\otimes_{\max}B\longrightarrow C\otimes B\big).
\]
In \cite[\S1.2]{Moradi} we fixed \(C=C_r^*(\Gamma)^{\op}\) for a
torsion-free cocompact lattice \(\Gamma\) in \(\mathrm{Sp}(2,1)\).
In the stably finite examples we recovered the bundle of
\cite[Remark~4.2]{DHP} over \(\T^{15}\) from \(J_C(B)\), up to
pullback and stabilization \cite[\S1.4 and \S2]{Moradi}.
A summand factoring through a nuclear algebra induces zero on
\(J_C\). Thus one can arrange simplicity by adding finite
dimensional representations without changing the map on this ideal.

It is instructive to compare the two computations with signs.
In the notation of \cite[Example~1.6(1)]{Moradi} the four nonzero components of
the rational bundle class and those of its opposite are
\[
       (a,b,c,abc)\quad\text{and}\quad(-a,b,-c,-abc)
\]
in degrees \(3,5,7,15\), respectively, with \(abc\ne0\).
Any pullback taking the first three entries on the right to the
corresponding entries on the left takes the fourth to \(-abc\).
Here multiplicativity of the pullback gives the contradiction.
In Section~\ref{families} we have no multiplicative map on the
cohomology of \(\T^3\). It is positivity of the three classes
in \eqref{virtual} which forces the identities on products of
degree one classes.

Here \(J_C(A)=0\) for every \(C\). More generally a nonnuclear
example cannot be retained as a completely positive contractive
retract of a nuclear algebra, as is seen by composing the
completely positive matrix approximations with the inclusion and
the retraction. Our second summand in \eqref{bundles} still
factors through a matrix algebra at the level of homomorphisms.
It vanishes on reduced \(K^0\) by \eqref{kzero}, but contributes
\(\ell_j\) to \(e_{j-1}-2e_j\). It is precisely this contribution
which we used in Lemma~\ref{choice}. The same summand contributes
the factor \((1+s_k+b_k')^r\) in \eqref{whitney}.

\subsection{The stably finite case}
The algebras of \cite[Theorems~1.10 and 1.11]{Moradi} and
the algebra \(A\) have a unique tracial state generating the
hyperfinite \(\mathrm{II}_1\) factor. Indeed in our case the
weak closures of the \(A_j\) in the trace representation are
finite type I von Neumann algebras. Their union is weakly dense,
so finite sets can be approximated in \(\|\cdot\|_2\) by
finite dimensional subalgebras. The closure
is a factor by uniqueness of the trace and is infinite dimensional
by faithfulness. There is, however, a difference at the level of
continuous families of projections.

\begin{proposition}\label{oldorder}
Let \(B\) be a unital \(C^*\)-algebra with a faithful tracial state,
\(K_1(B)=0\) and
\[
       (K_0(B),K_0(B)_+,[1_B])=(R,R_+,1),
       \qquad R=\Z\ \text{or}\ \Z[1/q],\quad q\geq2 .
\]
With \(\beta\) as in Section~\ref{tori}, we have
\begin{align*}
 K_0(C(\T^2,B))&=R\oplus\beta R,\\
 K_0(C(\T^2,B))_+&=\{0\}\cup\{r+\beta s:r,s\in R,\ r>0\}.
\end{align*}
In particular \(r+\beta s\mapsto r-\beta s\) is an order
automorphism.
\end{proposition}
\begin{proof}
Apply the split exact sequence for evaluation on the circle twice
and use Bott periodicity. The two mixed summands are zero since
\(K_1(B)=0\). Evaluation at a point gives \(r\). A projection
whose value has class zero at every point is zero by faithfulness
of the matrix trace.

Conversely write \(r=a/d\), \(s=b/d\) with \(a,b\in\Z\), \(a>0\),
where \(d=1\) or a power of \(q\), as appropriate. Take a matrix
projection over \(B\) of class \(1/d\). Its exterior product with
the direct sum of a line of Chern number \(b\) and \(a-1\)
trivial lines has class \(r+\beta s\).
\end{proof}

For the dimension-drop limit of \cite[Theorem~C]{Moradi} one
has \(R=\Z\) by \cite[Theorem~1.11]{Moradi}. For the tracially
AF algebras of \cite[Corollary~D]{Moradi} one takes
\(G_0=G_1=0\) in \cite[Theorem~1.10]{Moradi}, giving \(R=\Z[1/q]\).
Thus the change of sign in \eqref{transpose} is compatible with
the order in both cases. For our algebra the situation is different.
The point evaluations factor through matrices, so the maps on
\(K_1\) are just \(f_j^*\). Pullback from \(\T^3\) and restriction
to \(\T^3\) at points of the projective factors give compatible
splittings. Hence \(K_1(A)\) contains \(K^1(\T^3)\cong\Z^4\) as a
direct summand. Under the identification
\[
  \ker\big(K_0(C(\T,A))\longrightarrow K_0(A)\big)\cong K_1(A)
\]
given by suspension, the three \(U_i\) come from the coordinate
circles of this summand. The arrow is evaluation at \(1\).
In \eqref{line} it is the
presence of these classes which imposes a condition on the
coefficient of \(\beta\).

The examples of \cite[Theorem~C and Corollary~D]{Moradi} remain
stably distinct from their opposites after tensoring with any
UHF algebra.
For the algebra \(A\) of Theorem~\ref{main}, finite matrix
amplifications are covered by (ii). For every infinite dimensional
UHF algebra \(U\), however,
\[
          A\otimes U\cong A^{\op}\otimes U .
\]
Indeed \(U\) absorbs the Jiang--Su algebra \(\cZ\), since it is
simple, infinite dimensional and AF \cite[Theorem~3]{STW}. Hence
\(A\otimes U\) is a simple separable unital nuclear
\(\cZ\)-stable algebra satisfying the UCT. Its Elliott invariant
is isomorphic to that of its opposite, by transposition on
projections and unitaries and the identity on traces. The assertion
follows from the unital classification theorem
\cite{CGSTW,STW}, since \(U\cong U^{\op}\).
The same reasoning shows that \(A\) itself is not \(\cZ\)-stable.

\subsection{The purely infinite case}

The purely infinite algebras of \cite[Theorem~A]{Moradi} can be
chosen to have arbitrary countable pointed graded \(K\)-groups
and to satisfy the UCT. Those of \cite[Corollary~B]{Moradi} have
zero \(K\)-groups and nonzero identity in \(KK\), so they do
not satisfy the UCT. Both families are exact, nonnuclear and
\(\cO_\infty\)-absorbing. Even the stably finite examples remain
stably distinct from their opposites upon tensoring with
\(\cO_\infty\) \cite[Theorem~C and Theorem~1.10]{Moradi}.
Indeed, by \cite[Lemma~1.1]{Moradi},
\[
 J_C(B\otimes\cO_\infty)\cong J_C(B)\otimes\cO_\infty,
\]
and the bundle class is still detected after tensoring by
\(\cO_\infty\) \cite[Theorem~1.5(4)]{Moradi}.

Suppose that \(B\) is simple, separable, unital, nuclear and purely
infinite. By \cite[Corollary~4.2.2]{KP}, \(B\cong B^{\op}\) if and
only if there is a \(KK\)-equivalence from \(B\) to \(B^{\op}\)
taking \([1_B]\) to \([1_{B^{\op}}]\). In particular, if \(B\)
satisfies the UCT, then \(B\cong B^{\op}\)
\cite[Theorem~4.2.11]{KP}. This applies to
\(A\otimes\cO_\infty\) for the algebra of Theorem~\ref{main},
since \(A\) is AH and hence satisfies the UCT \cite{RS}. Indeed,
applying \cite[Corollaries~4.2.6 and 4.2.7]{KP} with \(\cO_\infty\)
as the first factor shows that \(A\otimes\cO_\infty\) is a UCT
Kirchberg algebra. A simple separable unital nuclear example which is
purely infinite would therefore give a negative answer to the UCT
problem. We do not know whether there is such an example.

There is also a direct reason why Lemma~\ref{descent} cannot be used
in this case. If \(B\) has properly infinite unit, take isometries
\(s,t\in B\) with orthogonal ranges. Then
\[
 [1-ss^*-tt^*]=-[1]\quad\text{in } K_0(C(Y,B))
\]
for every compact \(Y\), using constant projections. Taking the
complement of a projection in a matrix algebra now gives
\(K_0(C(Y,B))_+=K_0(C(Y,B))\).

In fact the stronger assertion about antihomomorphisms in
Theorem~\ref{main} is impossible for any separable exact algebra
with properly infinite unit.

\begin{proposition}\label{proper}
Let \(B\) be a separable exact unital \(C^*\)-algebra with properly
infinite unit. There is an injective \(*\)-antihomomorphism
from \(B\) into a proper corner of \(B\).
\end{proposition}
\begin{proof}
With \(s,t\) as above put \(p=1-ss^*\) and \(q=p-tt^*\).
The elements \(tp\) and \(tst^*+q\) in \(pBp\) have initial
projection \(p\) and range projections \(tpt^*\) and
\(tss^*t^*+q\), respectively. Thus \(pBp\) contains a unital copy
of \(\cO_2\). By Kirchberg's embedding theorem
\cite[Theorem~2.8]{KirPhil}, \(B^{\op}\) embeds into \(\cO_2\).
Composing the embeddings gives the required map into \(pBp\).
Since \(p<1\), this map is nonunital as a map into \(B\).
\end{proof}

\section{Cartan subalgebras}\label{cartan}

\subsection{The natural diagonal}
We first describe the diagonal coming from \eqref{bundles}.
Index the orthogonal line summands of \(E_j\) by binary words of
length \(j\), starting with \(F_\varnothing=E_0\). For \(|w|=j-1\)
put
\begin{equation}\label{words}
       F_{w0}=f_j^*F_w,\qquad F_{w1}=L_j\otimes F_w|_{z_j}.
\end{equation}
Let \(p_w\) be the projection onto \(F_w\). The diagonal entry
\(h_wp_w\) goes to
\((h_w\circ f_j)p_{w0}+h_w(z_j)p_{w1}\). Thus we may put
\[
       D^{(j)}=\bigoplus_{|w|=j} C(X_j)p_w,\qquad
       D=\overline{\bigcup_j D^{(j)}}.
\]

\begin{proposition}\label{naturaldiag}
For every choice of the \(M_j\) in \eqref{bundles}, \(D\) is
a \(C^*\)-diagonal of \(A\).
\end{proposition}
\begin{proof}
This follows from \cite[Definition~4.1 and Theorem~4.3]{LR}.
The two eigenvalue maps are \(f_j\) and the constant map with
value \(z_j\), with multiplicity lines \(\one\) and \(L_j\).
We give the argument since we will change the decomposition into
lines below.

For \(a\in A\) put \(Q_j(a)=\sum_{|w|=j}p_wap_w\).
The two summands of \(\phi_j\) preserve diagonal and off-diagonal
entries, so \(Q_j|_{A_n}=Q_n|_{A_n}\) for \(j\ge n\). By density
and contractivity \(Q_j(a)\) converges in norm for every \(a\).
Its limit defines a conditional expectation \(P:A\to D\), since
it has range in \(D\) and fixes \(D\) pointwise. As
\(\tau Q_j=\tau\), the expectation is faithful. If \(a\) commutes
with \(D\), then \(Q_j(a)=a\) for all \(j\), giving \(a=P(a)\in D\).

For \(|u|=|v|=n\) and \(a\in p_uA_np_v\), the only possible
nonzero entries of \(a\) at stage \(j\ge n\) are in the corners
\begin{equation}\label{matched}
          p_{us}A_jp_{vs},\qquad |s|=j-n .
\end{equation}
They have distinct rows and distinct columns. Hence \(a\)
normalizes \(D^{(j)}\) for \(j\ge n\) and therefore normalizes
\(D\). Such corners span each \(A_n\), proving regularity.
For \(u\ne v\) we have \(a^2=0\). Applying \(\id-P\) to the
union of the stages shows that the linear span of these
off-diagonal corners is dense in \(\ker P\).

Finally a character \(\chi\) of \(D\) takes the value one on
exactly one \(p_w\) of each length \(j\). For any state extension
\(\omega\) of \(\chi\) and \(a\in A_j\), Cauchy--Schwarz gives
\[
       \omega(a)=\omega(p_wap_w)=\chi(P(a)),
\]
since \(p_wA_jp_w=C(X_j)p_w\). Thus \(\omega=\chi\circ P\).
\end{proof}

\subsection{The spectrum and the twist}
The spectrum \(Y=\widehat D\) is the inverse limit of
\(X_j\times\{0,1\}^j\) with bonding maps
\begin{equation}\label{paths}
    (x,w0)\longmapsto(f_j(x),w),\qquad
    (x,w1)\longmapsto(z_j,w).
\end{equation}
Write a point as \(y=(\epsilon,(x_j)_{j\ge0})\), where
\(\epsilon\) is an infinite binary word. If there are infinitely
many ones, each \(x_n\) is determined by the first one after \(n\).
If \(\epsilon\) is eventually zero, take \(k\) such that
\(\epsilon_j=0\) for \(j>k\). The fibre is the inverse limit of
the \(X_j\), \(j\ge k\), under the surjections \(f_j\) for \(j>k\).
It is connected and contains
a copy of \(\T^3\), obtained by fixing the projective coordinates
in the tail at \([1:0:\cdots:0]\). Since the word space is totally
disconnected, these fibres are exactly the connected components of
\(Y\). In particular \(Y\) is not a Cantor space. See also
\cite{Raad} for the general description of the components.

Let \(\mathcal G\) be the Weyl groupoid of \((A,D)\) and
\(\mathcal L\) the line bundle associated to its twist.

\begin{proposition}\label{bisection}
There is a compact open bisection \(U\subset\mathcal G\) on
which \(\mathcal L\) is nontrivial.
\end{proposition}
\begin{proof}
Let \(Y_i\) be the clopen set where the first bit is \(i\), so
\(\one_{Y_i}=p_i\). The homeomorphism \(h:Y_0\to Y_1\) changing
the first bit keeps all \(x_j\) for \(j\ge1\) and all subsequent
bits fixed. The zeroth coordinate becomes \(z_1\).

Given \(y\in Y_0\), choose \(a\in p_1A_1p_0\) nonzero at
\(x_1(y)\) by a local trivialization and a cutoff. By
\eqref{matched}, at every later stage \(a\) takes the line indexed
by \(0s\) into that indexed by \(1s\) at the same point of the
base. Thus \(\alpha_a=h\) on its domain, as one sees by first
taking \(d\in D^{(j)}\) in \eqref{normalizer}. These domains
cover \(Y_0\). The germs of \(h\) give an open bisection \(U\),
compact since its source map is a homeomorphism onto \(Y_0\).

If \(\mathcal L|_U\) were trivial, Lemma~\ref{unitsection} would
give \(p_0\sim p_1\) in \(A\).
But \([p_1]-[p_0]=[L_1]-\one\) at stage one
restricts on \(\CP^1\) to the nonzero hyperplane difference.
The maps on \(K_0\) are injective by Section~\ref{system}.
\end{proof}

In particular this Weyl twist cannot be given by a global
continuous circle-valued two-cocycle on \(\mathcal G\), since the
underlying circle bundle of such a twist is trivial.

\subsection{Changing the diagonal}
We keep the algebras and all the connecting maps fixed. Let
\(T=B_{12}\) be the line of Section~\ref{tori}, pulled back from
the first two circles, and write \(b=[T]-\one=b_{12}\). We shall
use the fact that
\begin{equation}\label{trivialpair}
                T\oplus T^\vee\cong\one\oplus\one .
\end{equation}
Indeed over the two-torus a rank two complex bundle has a unit
section, since the fibre of its unit sphere bundle is \(S^3\)
and the base has dimension two. The orthogonal complement of the
section is isomorphic to the determinant line, which here is
trivial. Fix a unitary identification in \eqref{trivialpair}.

Pass to the stages \(1,4,7,\ldots\) and put \(I=\{4,7,10,\ldots\}\).
For \(m\in I\) set \(n=m-3\). The composite \(A_n\to A_m\)
has eight summands indexed, in chronological order, by the binary
words of length three. Consider the two words
\[
                         101,\qquad 111.
\]
The first digit evaluates at \(z_{n+1}\). The last evaluates at
\(z_m\), so every preceding multiplicity line contributes a fixed
one-dimensional vector space. Consequently, after identifying
these spaces with \(\C\), the sum of the two summands acts on
\begin{equation}\label{repeated}
 E_n|_{z_{n+1}}\otimes L_m\otimes\C^2
 \quad\text{by}\quad
 a(z_{n+1})\otimes 1_{L_m}\otimes 1_2,\qquad a\in A_n .
\end{equation}

For each \(S\subseteq I\) start with the natural diagonal at
stage one. At a step ending at \(m\in S\), split the last factor
of \eqref{repeated} as \(T\oplus T^\vee\) using
\eqref{trivialpair}. Label the two new summands \(101\) and
\(111\), respectively. Use the same splitting for every line of
\(E_n|_{z_{n+1}}\). In the other six summands and at every step
ending at \(m\notin S\), continue the existing splitting by
\eqref{words}. Denote the resulting diagonal at the retained
stages by \(D_S^{(m)}\), and its limit by \(D_S\).
Thus \(D_\varnothing=D\).

The change in \eqref{repeated} acts only on the multiplicity
space and commutes with the whole image of \(A_n\) on that
summand. In particular each old corner still has precisely the
form \eqref{matched} at the retained stages, with possible zero
entries. The new diagonals are nested at these stages and the
compression maps are compatible there. The proof of
Proposition~\ref{naturaldiag} applies verbatim to this subsequence.
We do not require compatibility at either of the two omitted
stages. The maps on the spectra are the same threefold composites
of \eqref{paths}, since the two evaluations in \eqref{repeated}
coincide. Hence all the spectra are canonically identified with
\(Y\).

\begin{lemma}\label{samegroupoid}
Under these identifications the Weyl groupoids of all the
\((A,D_S)\) are isomorphic. The bisection of
Proposition~\ref{bisection} has nontrivial line bundle for each
of the corresponding twists.
\end{lemma}
\begin{proof}
For words \(u,v\) of the same retained length \(n\), replace
the prefix \(v\) by \(u\), keeping the remaining bits and the
coordinates \(x_j\) for \(j\ge n\) fixed. The earlier coordinates
are determined by \eqref{paths}. As in the proof of
Proposition~\ref{bisection}, each such map is locally induced by
sections in the corresponding corner of \(A_n\). Conversely,
each section of this corner induces a restriction of this map.

To see that these germs exhaust the groupoid, let \(a\) be any
normalizer of \(D_S\) and \(y\) a point of its domain. Write
\(P_S\) for the expectation. The span of the corners just
described is dense, so there is a section \(c\) in one of them
with \(P_S(c^*a)(y)\ne0\), since \(P_S(a^*a)(y)>0\).
Take \(z\) in an open neighbourhood of \(y\) on which
\(P_S(c^*a)\) does not vanish. In the GNS representation of the
state obtained by evaluating \(P_S\) at \(z\), with cyclic
vector \(\xi\), the vectors \(a\xi\) and \(c\xi\) are nonorthogonal
eigenvectors for \(D_S\) with characters \(\alpha_a(z)\) and
\(\alpha_c(z)\). Indeed the formula for a normalizer gives
\(\|(d-d(\alpha_a(z)))a\xi\|^2=0\) for \(d\in D_S\), and similarly
for \(c\). Thus the characters agree throughout the neighbourhood.
This proves equality of germs. The prefix replacements and their
restrictions therefore give the same groupoid of germs, with the
same topology, for all \(S\). Compare the action description in
\cite{RT}. Finally stage one and its projections have been kept
fixed, so the argument with \(p_0,p_1\) applies to each twist.
\end{proof}

\subsection{Projections in the diagonal}
For an abelian subalgebra \(B\subset A\) let
\[
   \mathcal P_A(B)=\big\langle [p]\in K_0(A):
                 p=p^*=p^2\in B\big\rangle .
\]
Here it is important to use projections in \(B\) itself. In fact
the map \(K_0(D_S)\to K_0(A)\) is surjective for every \(S\).
At a retained stage \(m\), any one of the line projections \(p\)
is full in \(A_m\), and \(pA_mp=C(X_m)p\subset D_S^{(m)}\).
The inclusion of this corner induces an isomorphism on \(K_0\).
The assertion follows by continuity.

Let \(\iota_j:K^0(X_j)\to K_0(A)\) denote the canonical map.
With \(u=[1_A]\) as before, put
\[
        \lambda_j=\iota_j([L_j]),\qquad
        \eta_j=\iota_j([L_j]b) \qquad (j\ge1).
\]
The product in the last expression is taken at stage \(j\).

\begin{proposition}\label{diaggroups}
The family \(u,\lambda_j,\eta_j\), \(j\ge1\), is linearly independent
over \(\Z\). For each \(S\subseteq I\) one has
\begin{equation}\label{projectionformula}
  \mathcal P_A(D_S)=\Z u\ \oplus\
       \bigoplus_{j\ge1}\Z\lambda_j\ \oplus\
       \bigoplus_{j\in S}\Z\eta_j .
\end{equation}
\end{proposition}
\begin{proof}
Suppose \(r\lambda_j+s\eta_j\) belongs to the image of the preceding
stage. By injectivity and \eqref{kzero}, for some \(v\in K^0(X_{j-1})\)
we have
\[
        f_j^*v=[H_j]\rho_j^*\big([M_j](r+s b-\rank v)\big).
\]
The left side comes from \(X_{j-1}\) by \(\rho_j^*\). The classes
\(\one,[H_j]\) are linearly independent over \(K^0(X_{j-1})\)
by the projective bundle formula, since \(d_j\ge1\).
Thus \(f_j^*v=0\), so \(v=0\). As \([M_j]\) is a unit and
\(\one,b\) are independent, \(r=s=0\). Applying this to the
largest index of a finite relation proves independence.

Every projection in \(D_S\) belongs to some retained diagonal.
Indeed, approximate it by a self-adjoint element of such a
diagonal and cut at \(1/2\). The resulting projection can be
taken at distance less than one from the original and the two
commute, so they agree. Since \(X_m\) is connected, a projection
in \(D_S^{(m)}\) is a sum of line projections.

For a line \(F\) at stage \(j-1\), \eqref{kzero} gives
\[
   \iota_j([f_j^*F])=\iota_{j-1}([F])-\lambda_j.
\]
Thus appending a zero subtracts \(\lambda_j\) from the preceding
class. Appending a one gives \(\lambda_j\), except at a modified
pair in \eqref{repeated}, where it gives
\(\lambda_j+\eta_j\) or \(\lambda_j-\eta_j\) by
\eqref{trivialpair}. These computations of individual lines
also apply within a block of three steps. They prove containment
in the right side of \eqref{projectionformula}.

Conversely \(u\) and \(\lambda_1\) belong to \(\mathcal P_A(D_S)\).
At any step from \(n\) to \(m=n+3\), the three unchanged suffixes
\(001,010,100\) give, for any fixed prefix of length \(n\), line
projections of classes
\[
 \lambda_m,\qquad
 \lambda_{m-1}-\lambda_m,\qquad
 \lambda_{m-2}-\lambda_{m-1}-\lambda_m .
\]
This gives all three \(\lambda\)'s. If \(m\in S\), subtracting
\(\lambda_m\) from the class of the line with multiplicity
\(L_m\otimes T\) gives \(\eta_m\). This proves the reverse
containment.
\end{proof}

\begin{proof}[Proof of Theorem~\ref{many}]
By Corollary~\ref{unital}, every automorphism of \(A\) acts
trivially on \(K_0(A)\). An automorphism carrying \(D_S\) onto
\(D_{S'}\) would therefore give equality of their groups in
\eqref{projectionformula}, whence \(S=S'\).

Under stability the subgroup generated by projections in
\(D_S\otimes c_0\) is again \(\mathcal P_A(D_S)\), since a
projection in a \(c_0\)-sum has finite support. Every automorphism
of \(A\otimes\cK\) also acts trivially on \(K_0\). Indeed,
by Lemma~\ref{compression} the induced group automorphism scales
the trace pairing by some \(c>0\).
Proposition~\ref{rigid} applied to this automorphism and
its inverse gives \(c=c^{-1}=1\) and the identity on \(K_0\).
This proves the assertion after stabilization. The assertion
about the groupoids follows from Lemma~\ref{samegroupoid}.
\end{proof}

In particular no automorphism of the common Weyl groupoid
identifies two of these twists. Such an identification would
induce an isomorphism of the twisted reduced groupoid algebras
carrying one diagonal onto the other.

\end{document}